\documentclass[10pt,a4paper]{article}
\usepackage[T1]{fontenc}
\usepackage{mathtools}
\usepackage{tikz}
\usetikzlibrary{calc, positioning, arrows.meta, decorations.markings}
\usepackage{amssymb}
\usepackage{amsthm,amsmath}
\usepackage{thmtools,enumitem}
\usepackage{hyperref}
\author{Alper Erdem \\ alpererdem@mersin.edu.tr}
\title{On Semi Cauchy Alpha Convergence and Applications to Approximation Theory}
\date{}
\theoremstyle{plain}
\newtheorem{theorem}{Theorem}[section]
\newtheorem{lemma}[theorem]{Lemma}
\newtheorem{proposition}[theorem]{Proposition}
\newtheorem{corollary}[theorem]{Corollary}

\theoremstyle{definition}
\newtheorem{definition}[theorem]{Definition}
\newtheorem{example}[theorem]{Example}

\theoremstyle{remark}
\newtheorem{remark}[theorem]{Remark}

\begin{document}
	\maketitle
	\begin{abstract}
		In this paper, we introduce the notions of semi Cauchy alpha convergence and semi Cauchy exhaustiveness for sequences of functions defined between metric spaces. We establish several results describing the relationships between these concepts and classical notions. 
		As an application to approximation theory, we prove Korovkin-type theorems in the sense of some notions of exhaustiveness and it will be observed that the conditions in the classical Korovkin theorem can be extended.
	\end{abstract}
	\section{Introduction}
	Just as uniform convergence plays an important role in analysis, various versions of convergence for sequences of functions emerged for different needs. Among them, alpha convergence (also called continuous convergence) can be traced back at least to Courant \cite{courant} in 1914, where it appears explicitly in the literature. The main advantage of alpha convergence over pointwise and uniform convergence is that it guarantees the continuity of the limit function, even when the members of the sequence are not themselves continuous. This property was systematically studied by Hahn in 1921, who also noted that P. du Bois-Reymond \cite{bois} had used the term “continuous convergence” in 1887 in place of “pointwise uniform convergence.” Hahn \cite{hahn} further demonstrated that, under suitable conditions, alpha convergence may be interpreted as a particular form of uniform convergence. Later, in 1955, Schaefer extended the concept to general topological spaces \cite{sca}. Furthermore, Poppe \cite{pop} studied continuous convergence in relation to Ascoli-Arzelà type theorems.
	
	In the last quarter-century, different types of convergence for function sequences have been introduced and their properties have been examined. In 2003, Das and Papanastassiou defined new kinds of convergence for real-valued function sequences, characterizing compact metric spaces through these definitions \cite{papa1}. Later, Gregoriades and Papanastassiou introduced the notion of exhaustiveness, which is closely related to equicontinuity, and established relations between alpha convergence and pointwise convergence \cite{papa2}.
	
	In recent years, the framework has been extended to statistical and ideal context. Caserta, Di Maio, and Kočinac \cite{caserta1}, along with Caserta and Kočinac \cite{caserta}, studied the statistical versions of these convergence concepts and exhaustiveness. In 2020, Papanastassiou introduced a new perspective by defining "semi" versions, such as semi alpha convergence and semi uniform convergence \cite{papa3}. Das and Ghosh subsequently investigated the statistical versions of these semi-convergences \cite{ghosh}. Recently, Erdem and Tunç analyzed various convergence modes and their relations \cite{erdem4}, and introduced Cauchy alpha and uniform alpha convergence for function sequences \cite{erdem3}.
	
	On the other hand, Korovkin's theorem remains one of the most important theorems in constructive approximation theory \cite{korov}. While the original theorem was based on uniform convergence, it has been widely adapted to many different convergence concepts and positive linear operators acting on various spaces. A notable work by Gadjiev and Orhan \cite{gadi} established approximation theorems via statistical convergence. In 2005, Erkuş and Duman \cite{duman}, developed an $A$-statistical extension of the Korovkin-type approximation theorem.
	
	Relative uniform convergence was combined with statistical convergence methods, leading to the notions of statistical relative uniform convergence together with corresponding Korovkin-type approximation results in \cite{demirci}. Moreover,  the concept of statistical convergence with respect to the power series method was introduced and as an application they gave a Korovkin type approximation  in \cite{unv}, recently. Furthermore, the theory has been successfully adapted to abstract operator context; for instance, Campiti \cite{camp} studied Korovkin-type approximations specifically for set-valued continuous functions. In \cite{demirci2}, they extended their approach to modular function spaces. For related literature, see \cite{alto, ibrahim, ibrahim2, yildiz} and the references therein.

	In this paper, we introduce the semi Cauchy alpha convergence and notion of semi Cauchy exhaustiveness for sequences of functions between metric spaces. While classical notions like Cauchy alpha convergence and semi uniform exhaustiveness have been studied in the literature, a weaker framework based on these concepts has, to the best of our knowledge, not yet been considered. Although these notions are weaker than their original forms, their main advantage lies in the fact that they still preserve the fundamental characteristic properties of the original notions.
	We also provide some results concerning the relationships between classical notions. Finally, we establish Korovkin-type approximation theorems with respect to densely semi uniform and densely semi Cauchy exhaustiveness, showing that the conditions in the classical Korovkin theorem can be extended.

	\section{Definitions and Auxiliary Results}
	To enhance readability, in this section, we recall some basic definitions and notations. Throughout the paper, we write $X = (X,d)$ and $Y=(Y,\rho)$ to denote metric spaces unless or otherwise mentioned. By $B(x_0,\delta):=B_d(x_0,\delta)$ denotes the open ball with center $x_0$ and radius $ \delta>0$ with respect to metric $d$.
	The set of all $Y$-valued functions defined on
	$X$ is denoted by $Y^X$:
	\[Y^X=\left\{ f \, \,| \, \, f :X \to Y \, \text{is a function}\right\}.\]
	
	A function $f\in Y^X$ is said to be Cauchy continuous function if for every Cauchy sequence $(x_n)\subset X$ the sequence $(f(y_n))\subset Y$ is also a Cauchy sequence. The family of continuous, uniformly continuous and Cauchy continuous functions defined on $X$ to $Y$ are denoted by $C(Y^X)$, $UC(Y^X)$ and $CC(Y^X)$, respectively. It is well known that $UC(Y^X)\subset CC(Y^X)\subset C(Y^X)$. For simplicity, if the domain of the function is known, we write $C(Y^X)$, $UC(Y^X)$ and $CC(Y^X)$ simply as $C$, $UC$ and $CC$, respectively. This convention is applied consistently to all related notations throughout the paper.

	The family of sequences of functions and the family of sequence of continuous functions defined over $X$ to $Y$ is denoted by $\mathfrak{sf}(Y^X)$ and $\mathfrak{scf}(Y^X)$, respectively. For simplicity,
	if the domain of functions is known, $\mathfrak{sf}(Y^X
	)$ and $\mathfrak{scf}(Y^X)$ are abbreviated to $\mathfrak{sf}$ and $\mathfrak{scf}$, respectively :
	\[\mathfrak{sf}:=\mathfrak{sf}(Y^X)=\left\{ (f_n) \, \,| \, \, \forall n\in \mathbb{N}, \, f_n \in Y^X \right\}\]
	\[ \mathfrak{scf}:=\mathfrak{scf}(Y^X)=\left\{ (f_n) \, \,| \, \, \forall n\in \mathbb{N}, \, f_n \in C(Y^X) \right\}.\]

	We will use the following notations to describe various properties of function sequences. As $\mathfrak{c}_\mathfrak{sf}:=\mathfrak{c}_\mathfrak{sf}(Y^X)$, it denotes the set of all pointwise convergent sequences of functions on $X$ to $Y$ , while $\mathfrak{c}^u _\mathfrak{sf}:=\mathfrak{c}^u _\mathfrak{sf}(Y^X)$ represents sequences that are uniformly convergent. The subscript $\mathfrak{scf}$ denotes that the sequences consist of continuous functions, applied consistently across all related notations throughout this paper. We use the standard notation "$f_n \to f$" for the pointwise convergence and "$f_n \rightrightarrows f$" for the uniform convergence of the sequence $(f_n)$ to $f$.
	
	\begin{definition}{\cite{courant}}
		$(f_n)\in \mathfrak{sf}$ is \textit{alpha convergent} to $f\in Y^X$ on $X$ and denoted by $f_n \to_{\alpha} f$, if for every $x\in X$ and for every sequence $(x_n)$ of points of $X$ converging to $x$, the sequence $\left( f_n(x_n) \right)$ is convergent to $f(x)$. 
	\end{definition}
	The set of alpha convergent sequences of functions on $X$ to $Y$ will be denoted by $\mathfrak{c}^{\alpha} _\mathfrak{sf}(Y^X)$:  
	\[\mathfrak{c}^{\alpha} _\mathfrak{sf}:=\mathfrak{c}^{\alpha} _\mathfrak{sf}(Y^X)=\left\{ (f_n)\in \mathfrak{sf} \, \,| \, \, \exists f\in Y^X: \, f_n \to_{\alpha} f \right\}.\]
	
	It is proved in \cite{atha1} that the alpha convergence of the sequence $(f_n)$  at $x_0 \in X$ to $f$ is equivalent with the following condition:
	\[
	\begin{array}{cl}
		\forall \varepsilon>0, \exists \delta=\delta(x_0,\varepsilon)>0,& \exists n_0=n_0(x_0,\varepsilon)\in\mathbb{N} : \forall x\in B_d(x_0,\delta), \\ \\
		&  \forall n\geq n_0 \implies \rho ( f_n(x),f(x_0))< \varepsilon.
	\end{array}
	\]

	\begin{definition}\cite{erdem3}\label{cauchyalpha}
		$(f_n)\in \mathfrak{sf}$ is called \textit{Cauchy alpha convergent} to the function $f\in Y^X$ on $X$ and denoted by $f_n \to_{c\alpha} f$, if for every Cauchy sequences $(x_n)$ and $(y_n)$ of points of $X$ with $d(x_n,y_n)\to 0$, the sequence $\rho(f_n(x_n),f(y_n)) \to 0$. 
	\end{definition}
	
	We will use the notation $\mathfrak{c}^{c\alpha} _\mathfrak{sf}(Y^X)$ to denote set of all Cauchy alpha convergent sequences of functions in $Y^X$:
	\[\mathfrak{c}^{c\alpha} _\mathfrak{sf}:=\mathfrak{c}^{c\alpha} _\mathfrak{sf}(Y^X)=\left\{ (f_n)\in \mathfrak{sf} \, \,| \, \, \exists f\in Y^X : f_n \to_{c\alpha} f \right\}.\]

	Here are some facts related with alpha and Cauchy alpha convergence from \cite{erdem3, papa2, papa3}.
	\begin{lemma}\label{alpha} Let $(f_n)\in \mathfrak{sf}$ and $f\in Y^X$ be given. 
		\begin{enumerate}[label=(\roman*)]
			\item If $f_n\to_\alpha f $, then $f_n\to f$.
			\item If $X$ is compact set and $f_n \to_\alpha f$, then $f_n \rightrightarrows f$.
			\item If $f_n \rightrightarrows f$ and $f\in C$, then $f_n \to_\alpha f$.
			\item 	If  $f_n \to_{c\alpha} f$, then  $f\in CC$.
			\item If $f_n \to_{c\alpha} f$, then $f_n \to_{\alpha} f$.
			
			\item If $f_n \rightrightarrows f$  and $f\in CC$, then $f_n \to_{c\alpha} f$.
			\item If  $f_n\in CC$ for all $n\in\mathbb{N}$ and $f_n \rightrightarrows f$, then $f_n  \to_{c\alpha} f$.
			\item If $X$ is compact set, then $\mathfrak{c}^{\alpha} _\mathfrak{sf}=\mathfrak{c}^{c\alpha} _\mathfrak{sf}=\mathfrak{c}^{u\alpha} _\mathfrak{sf}$ and  $\mathfrak{c}^{\alpha} _\mathfrak{scf}=\mathfrak{c}^{c\alpha} _\mathfrak{scf}= \mathfrak{c}^{u\alpha} _\mathfrak{scf}=\mathfrak{c}^{u} _\mathfrak{scf}$.		
		\end{enumerate}
	\end{lemma}
	
	\begin{definition}\cite{papa2}
		$(f_n)\in\mathfrak{sf}$ is called \textit{exhaustive }at $x_0\in X$ if for every $\varepsilon>0$, there exist $\delta=\delta(\varepsilon,x_0)>0$ and $n_0=n_0(\varepsilon,x_0)\in \mathbb{N}$ such that for all $n\geq n_0$ and for all $x\in B_d (x_0,\delta)$ we have  $\rho \left(f_n(x),f_n(x_0)\right)<\varepsilon$.
	\end{definition}
	If $(f_n)$ is exhaustive for all $x\in X$ then we say $(f_n)$ is exhaustive on $X$. The set of exhaustive sequences of functions on $X$ to $Y$ will be denoted by $\mathfrak{e}  _\mathfrak{sf}:=\mathfrak{e} _\mathfrak{sf}(Y^X)$.
	
	It is proved in \cite{erdem4} that the exhaustiveness of the sequence $(f_n)$  at $x_0$ is equivalent with the following condition:
	
	For every sequences $(x_n)\subset X$ with the property $d(x_n, x_0)\to 0$, we have $\rho \left(f_n(x_n),f_n(x_0)\right)\to 0$.
	
	\begin{definition}\cite{ghosh} \label{ue}
		$(f_n)\in \mathfrak{sf}$ is called \textit{uniform exhaustive} on $X$ if for every $\varepsilon>0$ there exists $\delta=\delta(\varepsilon)>0$ and $n_0=n_0(\varepsilon)\in \mathbb{N}$ such that for all $n\geq n_0$ and for all $x,y\in X$ with $d(x,y)<\delta$ we have $\rho \left(f_n(x),f_n(y)\right)<\varepsilon$.
	\end{definition}
	The set of uniform exhaustive sequences of functions on $X$ to $Y$ will be denoted by $\mathfrak{e}^{u} _\mathfrak{sf}:=\mathfrak{e}^{u} _\mathfrak{sf}(Y^X)$. \\
	
	It is proved in \cite{erdem4} that the uniform exhaustiveness of the sequence $(f_n)$  on $X$ is equivalent with the following condition:
	
	For every pair of sequences $(x_n),(y_n)\subset X$ with the property $d(x_n,y_n)\to 0$, we have $\rho \left(f_n(x_n),f_n(y_n)\right)\to 0$.

	\begin{lemma}\label{exequi}
		Let $X$ be a compact metric space and $(g_n)\in \mathfrak{scf}$ be given. If $(g_n)$ is uniformly exhaustive on $X$, then $(g_n)$ is equicontinuous on $X$.
	\end{lemma}
	
	\begin{proof}
		Let $\varepsilon > 0$ be given. By the uniform exhaustiveness of $(g_n)$ on $X$, there exist $\delta_0 > 0$ and $n_0 \in \mathbb{N}$ such that for all $x, y \in X$ with $d(x,y) < \delta_0$ and for all $n \geq n_0$, we have
		\[
		|g_n(x) - g_n(y)| < \varepsilon.
		\]
		Since $X$ is a compact space and each $g_k$ is a continuous function for $k \in \{1, 2, \dots, n_0 - 1\}$, each $g_k$ is uniformly continuous on $X$. Thus, for each $k < n_0$, there exists $\delta_k > 0$ such that for all $x, y \in X$ with $d(x,y) < \delta_k$, we get
		\[
		|g_k(x) - g_k(y)| < \varepsilon.
		\]
		Now, if we choose $\delta = \min\{\delta_0, \delta_1, \dots, \delta_{n_0-1}\}$, then for all $x, y \in X$ with $d(x,y) < \delta$ and for all $n \in \mathbb{N}$, we have
		\[
		|g_n(x) - g_n(y)| < \varepsilon.
		\]
		Hence, the sequence $(g_n)$ is equicontinuous on $X$.
	\end{proof}
	
	\begin{definition}\cite{erdem2}\label{defsexh}
		$(f_n)\in \mathfrak{sf}$ is called \textit{semi uniform exhaustive} on $X$ if for every $\varepsilon>0$ there exists $\delta=\delta(\varepsilon)>0$ such that for all $n\in \mathbb{N}$ there exists $m\in \mathbb{N}$ with $m\geq n$ such that for all $x,y\in X$ with $d(x,y)<\delta$ we have $\rho \left(f_m(x),f_m(y)\right)<\varepsilon$.
	\end{definition}
	The set of semi uniform exhaustive sequences of functions on $X$ to $Y$ will be denoted by $\mathfrak{e}^{su} _\mathfrak{sf}:=\mathfrak{e}^{su} _\mathfrak{sf}(Y^X)$.
	\begin{proposition}
		Let $(f_n)\in \mathfrak{sf}$ be given. $(f_n)\in \mathfrak{e}^{su}_\mathfrak{sf}$ if and only if there exists a strictly increasing sequence of naturals $(n_k)\subset \mathbb{N}$ such that $(f_{n_k})\in \mathfrak{e}^u _\mathfrak
		{sf}$.
	\end{proposition}
	\begin{proof}
		Assume that $(f_n)\in \mathfrak{e}^{su} _\mathfrak{sf}$. From here, we construct $(n_k)\subset \mathbb{N}$ as follows:	From the condition of Definition \ref{defsexh}, there exists $n_1\geq 1$ such that for all $x,y\in X$ with $d(x,y)<\delta$ we have $\rho\left(f_{n_1}(x),f_{n_1}(y)\right)<\varepsilon$. Similarly, there exists $n_2\geq n_1+1$ such that for all $x,y\in X$ with $d(x,y)<\delta$ we have $\rho \left(f_{n_2}(x),f_{n_2}(y)\right)<\varepsilon$. Continuing in this manner, there exists $n_k\geq n_{k-1}+1$ such that for all $x,y\in X$ with $d(x,y)<\delta$ we have $\rho \left(f_{n_k}(x),f_{n_k}(y)\right)<\varepsilon$. Consequently, we get a strictly increasing sequence of naturals $(n_k)$ such that $(f_{n_k})\in \mathfrak{e}^u _\mathfrak{sf}$.
		
		Let $\varepsilon>0$ be given. Assume that there exists an increasing sequence of positive integers $(n_k)\subset \mathbb{N}$ such that $(f_{n_k})\in \mathfrak{e}^u _\mathfrak{sf}$. From uniform exhaustiveness there exists $\delta>0$ and $k^*\in \mathbb{N}$ such that for all $k\geq k^*$ and for all $x,y\in X$ with $d(x,y)\to 0$ we have $\rho \left(f_{n_k}(x),f_{n_k}(y)\right)<\varepsilon$. Since $n_k\geq n_{k^*}\geq k^*$ so that $n_{k^* +n}\geq k^*+n >n$ for all $k\geq k^*$, then one can choose $m=n_{k^* +n}$ for all $n\in \mathbb{N}$ then for all $x,y\in X$ with $d(x,y)<\delta$ we have $\rho \left(f_m(x),f_m(y)\right)=\rho \left(f_{n_{k^*+n}}(x),f_{n_{k^*+n}}(y)\right)<\varepsilon$.
	\end{proof}
	Remind that, for $A \subseteq \mathbb{N}$, we denote the natural density of $A$ by
	$$
	d(A) = \lim_{n \to \infty} \frac{|\{k \in A : k \leq n\}|}{n}
	$$
	if the limit exists, where $|A|$ denotes of the cardinality of the finite set $A$. It is well known that if $d(A_1) = d(A_2) = 1$ for $A_1, A_2 \subset \mathbb{N}$ then $d(A_1 \cap A_2) = 1$.
	
	\begin{definition}\label{denslysemi}
		$(f_n)\in \mathfrak{sf}$ is called \textit{densely semi uniform exhaustive} on $X$ if there exists a strictly increasing sequence of positive integers $(n_k) \subset \mathbb{N}$, with natural density $d(\{n_k\}) = 1$, such that the subsequence $(f_{n_k})$ is uniform exhaustive on $X$.
	\end{definition}
	
	From Definition \ref{defsexh} and Definition \ref{denslysemi}, it is clear that if a sequence is densely semi uniform exhaustive, it is also semi uniform exhaustive. 
	
	\begin{remark}
		From Definition \ref{ue} and Definition \ref{defsexh}, it is clear that uniform exhaustiveness implies semi uniform exhaustiveness while reverse implication may fail. Indeed, for each $n\in \mathbb{N}$, consider the sequence $f_n:\mathbb{R}\to \mathbb{R}$, 
		\[
		f_n(x)=\begin{cases}
			x^2,& \text{if $n$ is odd}\\
			0,& \text{if $n$ is even.}
		\end{cases}
		\]
		For the sequence $(n_k)=(k)$ where $k\in \mathbb{N}$, it is evident that $(f_{n_k}) \in \mathfrak{e}^{u}_{\mathfrak{sf}}$ which implies $(f_n)\in \mathfrak{e}^{su}_\mathfrak{sf}$. However, $(f_n)\not\in \mathfrak{e}^{u} _\mathfrak{sf}$. This is because for the sequences $(x_n)=(\sqrt{n})$ and $(y_n)=(\sqrt{n+1})$, we have $|x_n-y_n|\to 0$ while $|f_n(x_n)-f_n(y_n)|\not \to 0$.
	\end{remark}
	
	\begin{definition}\cite{erdem4}\label{def2}
		$(f_n)\in\mathfrak{sf}$ is called \textit{Cauchy exhaustive} on $X$ if every Cauchy sequence $(x_n),(y_n)\subset X$ with $d(x_n,y_n)\to 0$, we have $\rho \left(f_n(x_n),f_n(y_n)\right)\to 0$.
	\end{definition}
	The set of Cauchy exhaustive sequences of functions on $X$ to $Y$ will be denoted by $\mathfrak{e}^{c} _\mathfrak{sf}:=\mathfrak{e}^{c} _\mathfrak{sf}(Y^X)$.
	\begin{remark}
		From Definition \ref{def2} one can see Cauchy exhaustiveness implies exhaustiveness while reverse implication may fail. Consider the functions $f_n:(0,\infty)\to \mathbb{R}$, $f_n(x)=(n+x)/(nx)$ for $n\in \mathbb{N}$. It is clear that $(f_n)$ is pointwise exhaustive on $(0,\infty)$ while not Cauchy exhaustive. Indeed, for the Cauchy sequences $(x_n)=(1/n)$ and $(y_n)=(1/n^2)$ with $d(x_n,y_n)\to 0$ while $|f_n(x_n)-f_n(y_n)|\to \infty \neq 0$, that is, $(f_n)\not \in \mathfrak{e}^c _\mathfrak{sf}$.
	\end{remark}
	
	\begin{proposition}\label{prop36}
		Let $(f_n)\in \mathfrak{sf}$ and $f\in Y^X$ be given. If $f_n\to_{c\alpha} f$ then $(f_n)\in \mathfrak{e}^c _\mathfrak{sf}$.
	\end{proposition}
	\begin{proof}
		Let the Cauchy sequences $(x_n),(y_n)\subset X$ with $d(x_n,y_n)\to 0$ and $\varepsilon>0$ be given. From Cauchy alpha convergence, there exists $n_0\in \mathbb{N}$ such that for all $n\geq n_0$ we have $\rho \left(f_n(x_n),f(y_n)\right)<\varepsilon/2$. Then for all $n\geq n_0$ we have
		\[
		\rho \left(f_n(x_n),f_n(y_n)\right)\leq \rho \left(f_n(x_n),f(y_n)\right)+\rho \left(f(y_n),f_n(y_n)\right)<\varepsilon.
		\]
		That is, $\rho \left(f_n(x_n),f_n(y_n)\right)\to 0$, so $(f_n)\in \mathfrak{e}^c _\mathfrak{sf}$.
	\end{proof}
	Here are some facts related with Cauchy exhaustiveness.
	\begin{lemma}\label{lemmy}\cite{erdem4}
		Let $(f_n)\in \mathfrak{sf}$ and $f\in Y^X$ be given.
		
		\begin{enumerate}[label=(\roman*)]
			\item "If $(f_n)\in \mathfrak{e}^u _\mathfrak{sf}$, then $(f_n)\in \mathfrak{e}^c _\mathfrak{sf}$" and "If $(f_n)\in \mathfrak{e}^c _\mathfrak{sf}$, then $(f_n)\in \mathfrak{e} _\mathfrak{sf}$".
			\item If $(f_n)\in \mathfrak{e}^c _\mathfrak{sf}$ and $f_n\rightrightarrows f$, then $f\in CC(Y^X)$.
			\item If $(f_n)\in \mathfrak{e}^c _\mathfrak{sf}$ and $f_n\rightrightarrows f$, then $f_n\to_{c\alpha} f$.
			\item Let $X$ be a totally bounded set then $\mathfrak{e}^c _\mathfrak{sf} = \mathfrak{e}^u _\mathfrak{sf}$.
			\item If $f_n\to_{c\alpha} f$ then $(f_n)\in \mathfrak{e}^c _\mathfrak{sf}$.
		\end{enumerate}
	\end{lemma}
	\begin{definition}\label{denslycauchy}
		$(f_n)\in \mathfrak{sf}$ is called \textit{densely semi Cauchy exhaustive} on $X$ if there exists a strictly increasing sequence of positive integers $(n_k) \subset \mathbb{N}$, with natural density $d(\{n_k\}) = 1$, such that the subsequence $(f_{n_k})$ is Cauchy exhaustive on $X$.
	\end{definition}
	
	From Definition \ref{denslycauchy} and Definition \ref{semicex}, that if a sequence is densely semi Cauchy exhaustive, it is also semi Cauchy exhaustive. 
	\section{Main Results}
	In this section, firstly we define a new mode of convergence that guarantees the limit function is Cauchy continuous and is weaker than Cauchy alpha convergence.
	\begin{definition}\label{tnmyda}
		$(f_n)\in\mathfrak{sf}$ is called \textit{semi Cauchy alpha convergent} to $f\in Y^X$ on $X$ and denoted by $f_n\to_{sc\alpha} f$ if
		\begin{enumerate}[label=(\roman*)]
			\item $f_n \to f$
			\item There exists a strictly increasing sequence of positive integers $(n_k)$ such that $(f_{n_k})$ is Cauchy alpha convergent to $f$ on $X$.
		\end{enumerate}
		hold. 
		
		The set of semi Cauchy alpha convergent sequences of functions on $X$ to $Y$ will be denoted by $\mathfrak{c}^{sc\alpha} _\mathfrak{sf}(Y^X)$:
		\[
		\mathfrak{c}^{sc\alpha} _\mathfrak{sf}:=\mathfrak{c}^{sc\alpha} _\mathfrak{sf}(Y^X)=\left\{(f_n)\in \mathfrak{sf} \,\,\,|\,\,\,\exists f\in Y^X : f_n\to_{sc\alpha} f\right\}.
		\]
	\end{definition}
	If $(f_n)$ satisfies the condition (ii) in Definition \ref{tnmyda}, then we call $(f_n)$ has the semi Cauchy alpha property with respect to the function $f$.
	
	\begin{remark}
		Even if $(f_n)$ has semi Cauchy alpha property with respect to the function $f\in Y^X$, it may not be semi Cauchy alpha convergent to $f$. Indeed, let for all $n\in \mathbb{N}$, the functions $f_n:\mathbb{R}\to \mathbb{R}$,
		\[
		f_n(x)=\begin{cases}
			\displaystyle	1,& n\,\,\, \text{even}\\ \\
			\displaystyle	\frac{1}{n},& n\, \,\,\text{odd}
		\end{cases}
		\]
		be given. The sequence $(f_n)$ has the semi Cauchy alpha property with respect to the function $f\equiv 0$ but it lacks semi Cauchy alpha convergence to $f$.
	\end{remark}
	
	By comparing Definition \ref{cauchyalpha} and Definition \ref{tnmyda}, it is clear that the Cauchy alpha convergence is stronger than the semi Cauchy alpha convergence:
	
	\begin{proposition}
		If $f_n\to_{c\alpha} f $, then $f_n \to_{sc\alpha} f$ that is $\mathfrak{c}^{c\alpha} _\mathfrak{sf} \subset \mathfrak{c}^{sc\alpha} _\mathfrak{sf}$.
	\end{proposition}
	
	Just like Cauchy alpha convergence, semi Cauchy alpha convergence ensures the Cauchy continuity of the limit function. More specifically, the semi Cauchy alpha property guarantees Cauchy continuity of related function.
	\begin{proposition}\label{prop7}
		If $(f_n)\in \mathfrak{sf}$ has the semi Cauchy alpha property with respect to the function $f\in Y^X$, then $f\in CC$.
	\end{proposition}
	\begin{proof}
		Let $(x_n)\subset X$ be a Cauchy sequence and $\varepsilon>0$ be given. Since $(f_n)$ has the semi Cauchy alpha property with respect to $f$, there exists increasing sequence of naturals $(n_k)\subset \mathbb{N}$ such that $(f_{n_k})$ is Cauchy alpha convergent to $f$, i.e., there exists $k_0\in \mathbb{N}$ such that for all $k\geq k_0$ and for all $p\in \mathbb{N}_0$ we have $
		\rho \left(f_{n_k}(x_k),f(x_k)\right)<\varepsilon/2$ and $\rho \left(f_{n_k}(x_k),f(x_{k+p})\right)<\varepsilon /2$. Hence, for all $k\geq k_0$ and for all $p\in \mathbb{N}_0$ we have
		\[
		\rho\left(f(x_k),f(x_{k+p})\right)\leq \rho \left(f_{n_k}(x_k),f(x_k)\right)+\rho \left(f_{n_k}(x_{n_k}),f(x_{k+p}))\right)<\varepsilon.
		\]
		Therefore, $(f(x_k))$ is a Cauchy sequence, that is, $f$ is Cauchy continuous on $X$.
	\end{proof}
	\begin{corollary}
		Let $(f_n)\in \mathfrak{sf}$ and $f\in Y^X$ be given. If $f_n\to_{sc\alpha} f$, then $f\in CC$.
	\end{corollary}
	
	\begin{remark}{\label{remark1}}
		While semi Cauchy alpha convergence is strictly weaker than Cauchy alpha convergence, it is stronger than pointwise convergence. So there exist examples such that
		\begin{enumerate}[label=(\roman*)]
			\item A function sequence is semi Cauchy alpha convergent but not Cauchy alpha convergent.
			\item A function sequence is pointwise convergent but not semi Cauchy alpha convergent.
		\end{enumerate}
		For (i), let the functions $f_n:[0,\infty)\to [0,\infty)$, 
		\[
		f_n(x)=\begin{cases}
			x^n, & n\,\,\text{is even}\\ \\
			\displaystyle	\frac{x}{n},& n\,\,\text{is odd}
		\end{cases}
		\]
		be given. It is clear that $(f_n)$ is semi Cauchy alpha convergent to zero function while it lacks Cauchy alpha convergence. Indeed, for $x=1$, $(f_n)$ lacks alpha convergence, so it lacks Cauchy alpha convergence.
		
		For (ii) consider the functions $f_n:(0,1)\to \mathbb{R}$,  $f_n(x)=1/x$ for $n\in \mathbb{N}$. It is clear that $f_n\to f$ where $f(x)=1/x$ but it is not semi Cauchy alpha convergent. Indeed, the limit function $f$ is not Cauchy continuous so that the function sequence $(f_n)$ can not be Cauchy alpha convergent to $f$.
	\end{remark}
	
	\begin{proposition}
		If $(f_n)\in \mathfrak{sf}$ has semi Cauchy alpha property with respect to the function $f\in Y^X$ and $f_n \rightrightarrows f$, then $f_n \to_{c\alpha} f$.
	\end{proposition}
	\begin{proof}
		Let  $(x_n),(y_n)\subset X$ be Cauchy sequences with $d(x_k,y_k)\to 0$ and $\varepsilon>0$ be given. From semi Cauchy alpha property, there exists increasing sequence of natural $(n_k)\subset \mathbb{N}$ such that $(f_{n_k})$ is Cauchy alpha convergent to $f$, that is, there exists $k_0\in \mathbb{N}$ such that for all $k\geq k_0$ we have $\rho \left(f_{n_k} (x_k),f(y_k)\right)<\varepsilon/3$. Moreover, from uniform convergence there exists $k_1\in \mathbb{N}$ such that for all $k\geq k_1$ and for all $x\in X$ we have $\rho \left(f_k(x),f(x)\right)<\varepsilon/3$. Thus, for all $k\geq \max\{k_0,k_1\}$ we have
		\[
		\begin{array}{cl}
			\rho \left(f_k(x_k),f(y_k)\right) & \leq\rho \left(f_k(x_k),f(x_k)\right)+ \rho \left(f(x_k),f_{n_k}(y_k) \right)  \\ \\
			&\,\,\,\, + \rho \left(f_{n_k}(y_k),f(y_k)\right)\\ \\
			&<\varepsilon.
		\end{array}
		\]
	\end{proof}
	\begin{remark}
		Alpha convergence and semi Cauchy alpha convergence have no direct relation. So that, there exist examples such that 
		\begin{enumerate}[label=(\roman*)]
			\item A function sequence is semi Cauchy alpha convergent but not alpha convergent.
			\item A function sequence is alpha convergent but not semi Cauchy alpha convergent.
		\end{enumerate}
		For (i), consider the functions $f_n:[0,1]\to \mathbb{R}$,
		\[
		f_n(x)=\begin{cases}
			0,& \text{if $n$ is even}\\
			nx(1-x)^n,& \text{if $n$ is odd.}
		\end{cases}
		\]
		It is clear that $(f_n)$ is semi Cauchy alpha convergent to $f\equiv 0$ while it lacks alpha convergence. Indeed, for $(x_n)=(1/n)$ with $x_n\to 0$  we have $f_n(x_n)=(1-\frac{1}{n})^n \to e \neq 0 =f(0)$.
		
		For (ii) consider the function sequence $(f_n)$ in Remark \ref{remark1} (ii). It is clear that $(f_n)$ is alpha convergent to $f$ on $(0,1)$ where $f(x)=\frac{1}{x}$ but it lacks semi Cauchy alpha convergence, since the limit function is not Cauchy continuous.
	\end{remark}
	To provide a clear overview and make it easier to compare all the convergence notions discussed throughout this paper, we have collected their hierarchical relationships in Figure 1.
	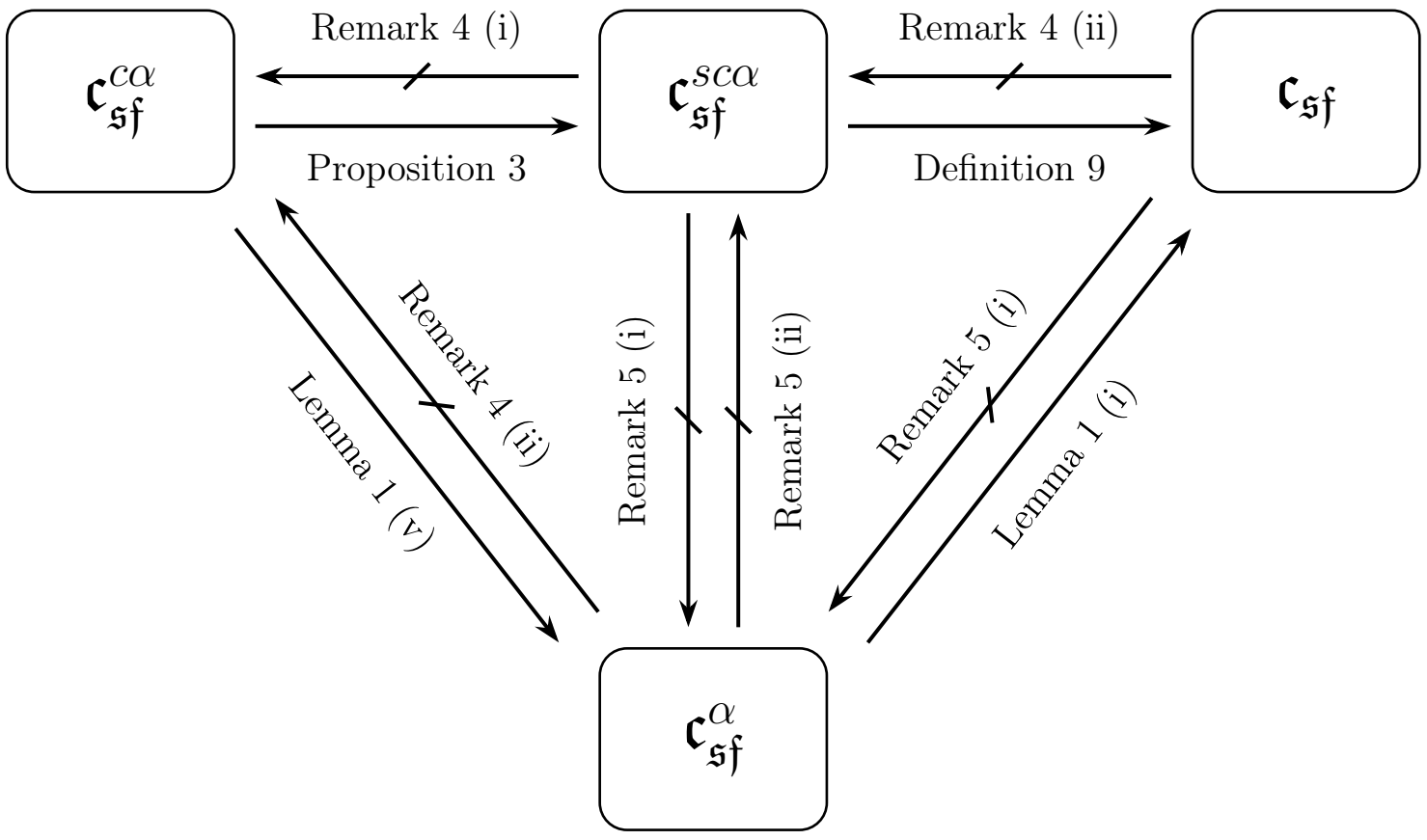
\begin{figure}[htbp]
		\centering
		\resizebox{0.8\textwidth}{!}{%
			\begin{tikzpicture}[
				scale=0.55, 
				>={Stealth[length=3mm, width=2mm]},
				node distance=4cm and 4cm, 
				mynode/.style={
					draw, thick, rounded corners=3mm,
					minimum width=2.5cm, minimum height=2.0cm,
					align=center, font=\huge 
				},
				obliqueCross/.style={
					decoration={
						markings,
						mark=at position 0.5 with {
							\draw[-] (-4pt,-4pt) -- (4pt,4pt);
						}
					},
					postaction={decorate}
				},
				lbl/.style={
					font=\large,
					inner sep=8pt 
				}
				]
				
				\node[mynode] (N1) {$\mathfrak{c}_{\mathfrak{sf}}^{c\alpha}$};
				\node[mynode, right=of N1] (N2) {$\mathfrak{c}_{\mathfrak{sf}}^{sc\alpha}$};
				\node[mynode, right=of N2] (N3) {$\mathfrak{c}_{\mathfrak{sf}}$};
				\node[mynode, below=5cm of N2] (N4) {$\mathfrak{c}_{\mathfrak{sf}}^{\alpha}$};
				
				\def\offset{4mm} 
				\def\paroffset{5mm} 
				
				\draw[<-, very thick, obliqueCross] ($(N1.east) + (\offset, \paroffset)$) -- ($(N2.west) + (-\offset, \paroffset)$) 
				node[midway, above, lbl] {Remark 4 (i)}; 
				\draw[->, very thick] ($(N1.east) + (\offset, -\paroffset)$) -- ($(N2.west) + (-\offset, -\paroffset)$) 
				node[midway, below, lbl] {Proposition 3};
				
				\draw[<-, very thick, obliqueCross] ($(N2.east) + (\offset, \paroffset)$) -- ($(N3.west) + (-\offset, \paroffset)$) 
				node[midway, above, lbl] {Remark 4 (ii)}; 
				\draw[->, very thick] ($(N2.east) + (\offset, -\paroffset)$) -- ($(N3.west) + (-\offset, -\paroffset)$) 
				node[midway, below, lbl] {Definition 9};
				
				\draw[->, very thick, obliqueCross] ($(N2.south) + (-\paroffset, -\offset)$) -- ($(N4.north) + (-\paroffset, \offset)$) 
				node[midway, left=2pt, lbl] {\rotatebox{90}{Remark 5 (i)}};
				\draw[<-, very thick, obliqueCross] ($(N2.south) + (\paroffset, -\offset)$) -- ($(N4.north) + (\paroffset, \offset)$) 
				node[midway, right=2pt, lbl] {\rotatebox{90}{Remark 5 (ii)}};
				
				\coordinate (N1se_ext) at ($(N1.south east) + (4mm, -4mm)$);
				\coordinate (N4nw_ext) at ($(N4.north west) + (-4mm, 4mm)$);
				\draw[<-, very thick, obliqueCross] ($(N1se_ext)!5mm!90:(N4nw_ext)$) -- ($(N4nw_ext)!5mm!-90:(N1se_ext)$) 
				node[midway, sloped, above, lbl] {Remark 4 (ii)};
				\draw[->, very thick] ($(N1se_ext)!5mm!-90:(N4nw_ext)$) -- ($(N4nw_ext)!5mm!90:(N1se_ext)$) 
				node[midway, sloped, below, lbl] {Lemma 1 (v)};
				
				\coordinate (N3sw_ext) at ($(N3.south west) + (-4mm, -4mm)$);
				\coordinate (N4ne_ext) at ($(N4.north east) + (4mm, 4mm)$);
				\draw[<-, very thick] ($(N3sw_ext)!5mm!90:(N4ne_ext)$) -- ($(N4ne_ext)!5mm!-90:(N3sw_ext)$) 
				node[midway, sloped, below, lbl] {Lemma 1 (i)};
				\draw[->, very thick, obliqueCross] ($(N3sw_ext)!5mm!-90:(N4ne_ext)$) -- ($(N4ne_ext)!5mm!90:(N3sw_ext)$) 
				node[midway, sloped, above, lbl] {Remark 5 (i)};
				
		\end{tikzpicture}}
		\caption{Relations between some types of convergences}
	\end{figure}

	Now we introduce a new notion of exhaustiveness that is weaker than Cauchy exhaustiveness and stronger than exhaustiveness.

	\begin{definition}{\label{semicex}}
		The sequence $(f_n)\in\mathfrak{sf}$ is called \textit{semi Cauchy exhaustive} on $X$ if there exists increasing sequence of naturals $(n_k)\subset \mathbb{N}$ such that $(f_{n_k})$ is Cauchy exhaustive on $X$.
	\end{definition}
	The set of semi Cauchy exhaustive sequences of functions on $X$ to $Y$ will be denoted by $\mathfrak{e}^{sc} _\mathfrak{sf}:=\mathfrak{e}^{sc} _\mathfrak{sf}(Y^X)$.

	\begin{remark}
		While Cauchy exhaustiveness is strictly weaker than uniform exhaustiveness, it is stronger than semi Cauchy exhaustiveness. So that, there exist examples such that 
		\begin{enumerate}[label=(\roman*)]
			\item A function sequence is semi Cauchy exhaustive but not Cauchy exhaustive.
			\item A function sequence is Cauchy exhaustive but not uniform exhaustive.
		\end{enumerate}
		
		For (i) let for all $n\in \mathbb{N}$, the functions $f_n:(0,1)\to \mathbb{R}$,
		\[
		f_n(x)=\begin{cases}
			\displaystyle	\frac{1}{x},& n\,\text{even} \\
			0,& n\, \text{odd}
		\end{cases}
		\]
		be given. It is clear that $(f_n)$ is not Cauchy exhaustive while $(f_n)$ is semi Cauchy exhaustive. Indeed, for the sequences $x_n=1/n$ and $y_n=1/n^2$ ($n\in\mathbb{N}$) with $|x_n-y_n|\to 0$ while $	|f_n(x_n)-f_n(y_n)|\not \to 0$.
		
		For (ii) consider the functions $f_n:\mathbb{R}\to \mathbb{R}$, $f_n(x)=x^2+\frac{1}{n}$ for $n\in \mathbb{N}$. While $(f_n)$ is Cauchy exhaustive, it is not uniform exhaustive. Indeed, for the sequences $(x_n)=(\sqrt{n+1})$ and $(y_n)=(\sqrt{n})$ with $|x_n-y_n|\to 0$ while $|f_n(x_n)-f_n(y_n)|=1\not\to 0$.
	\end{remark}
	
	\begin{remark}
		From Definition \ref{defsexh} and Definition \ref{semicex}, it is clear that semi uniform exhaustiveness implies semi Cauchy exhaustiveness while reverse implication may fail. Indeed, for $n\in \mathbb{N}$, let the functions $f_n:(0,\infty)\to \mathbb{R}$, 
		\[
		f_n(x)=\begin{cases}
			x^2, & \text{if $n$ is prime}\\
			\displaystyle	\frac{1}{x},&  \text{otherwise}
		\end{cases}
		\]
		be given. For $n_k=p_k$ where $p_k$ is the k-th prime number, the subsequence $(f_{n_k}) \in \mathfrak{e}^{c} _{\mathfrak{sf}}$ while there is no subsequence of $(f_n)$ that makes it uniform exhaustive.
	\end{remark}
	
	\begin{remark}
		Both semi Cauchy exhaustiveness and semi uniform exhaustiveness have no direct relation with exhaustiveness. So that, there exist examples such that 
		\begin{enumerate}[label=(\roman*)]
			\item A function sequence is semi Cauchy exhaustive but not exhaustive.
			\item A function sequence is exhaustive but not semi Cauchy exhaustive.
			\item A function sequence is semi uniform exhaustive but not exhaustive.
			\item A function sequence is exhaustive but not semi uniform exhaustive.
		\end{enumerate}

		For (i) and (iii) define for each $n\in \mathbb{N}$, $f_n:\mathbb{R}\to \mathbb{R}$, \[
		f_n(x)=\begin{cases}
			0,& \text{if $n$ is perfect square}\\
			nx,& \text{otherwise}.
		\end{cases}\] 
		It is clear that for $n_k=k^2$ with $k\in \mathbb{N}$, $(f_{n_k})$ is both Cauchy exhaustive and uniform exhaustive, that is, $(f_n)\in \mathfrak{e}^{su}_\mathfrak{sf}\cap (f_n)\in \mathfrak{e}^{sc}_\mathfrak{sf}$ while it lacks exhaustiveness at $x_0$. Indeed, for sequence $x_n=\frac{1}{n}$ with $x_n\to 0$ we have $|f_n(x_n)-f_n(0)|\not \to 0$.
		
		For (ii) consider the sequence of constant functions $f_n:(0,1)\to \mathbb{R}$, $f_n(x)=\frac{1}{x}$. Although $(f_n)\in \mathfrak{e}_{\mathfrak{sf}}$, it lacks both semi uniform and semi Cauchy uniform exhaustiveness. Indeed, let an arbitrary sequence of increasing naturals $(n_k)\subset \mathbb{N}$ be given. For the sequences $(x_k)=\frac{1}{k}$ and $(y_k)=\frac{1}{k+1}$ with $|x_k-y_k|\to 0$ while $|f_{n_k}(x_k)-f_{n_k}(y_k)|=1\not\to 0$. 
		
		For (iv) consider the sequence of constant functions $f_n:\mathbb{R}\to \mathbb{R}$, $f_n(x)=x^2$ for each $n\in \mathbb{N}$. Although $(f_n)$ is exhaustive, it is not semi uniform exhaustive. Indeed, let arbitrary increasing sequence of naturals $(n_k)\subset \mathbb{N}$ be given. Then consider the sequences $(x_k)=(k+\frac{1}{k})$ and $(y_k)=(k)$ with $|x_k-y_k|\to 0$ while $|f_{n_k}(x_k)-f_{n_k}(y_k)|\to 2 \neq 0$. So that, $(f_n)\not\in \mathfrak{e}^{su}_\mathfrak{sf}$.
	\end{remark}
	Now, we give the analogous of Proposition \ref{prop36}.
	\begin{proposition}\label{prop17}
		Let $(f_n)\in \mathfrak{sf}$ and $f\in Y^X$ be given. If $(f_n)$ has semi Cauchy alpha property with respect to $f$, then $(f_n) \in \mathfrak{e}^{sc} _\mathfrak{sf}$. 
	\end{proposition}
	\begin{proof}
		Let $\varepsilon>0$ be given and assume that $(f_n)$ has semi Cauchy alpha property with respect to a function $f\in Y^X$, that is, there exists increasing positive naturals $(n_k)\subset \mathbb{N}$ such that  $(f_{n_k})$ is Cauchy alpha convergent to $f$, which implies $(f_{n_k})\in \mathfrak{e}^c _\mathfrak{sf}$ from Proposition \ref{prop36}. Hence, $(f_{n})\in \mathfrak{e}^{sc} _\mathfrak{sf}$.
	\end{proof}
	\begin{corollary}
		Let $(f_n)\in \mathfrak{sf}$ and $f\in Y^X$ be given. If $f_n\to_{sc\alpha} f$ if and only if $f_n\to f$ and $(f_n)\in \mathfrak{e}^{sc} _\mathfrak{sf}$.
	\end{corollary}
	So, one may think about is it possible to weaken the hypothesis of Lemma \ref{lemmy} (i) and (ii) to  still hold? The answer is given in the following proposition
	\begin{proposition}\label{prop8}
		Let $(f_n)\in \mathfrak{sf}$ and $f\in Y^X$ be given. If $(f_n)\in \mathfrak{e}^{sc}_\mathfrak{sf}$ and $f_n\rightrightarrows f$, then $f\in CC$.
	\end{proposition}
	\begin{proof}
		Let $(x_n)\subset X$ be a Cauchy sequence $\varepsilon>0$ be given. From uniform convergence of $(f_n)$ there exists $k_0\in \mathbb{N}$ such that for all $k\geq k_0$ and for all $x\in X$ we have $\rho \left(f_k(x),f(x)\right)<\varepsilon/3$. Also, by semi Cauchy exhaustiveness there exists an increasing sequence of naturals $(n_k)\subset \mathbb{N}$ such that $(f_{n_k})$ is Cauchy exhaustive, i.e., there exists $k_1\in \mathbb{N}$ such that for all $k\geq k_1$ and for all $p\in \mathbb{N}_0$ we have $\rho \left(f_{n_k}(x_k), f_{n_k}(x_{k+p})\right)<\varepsilon/3$. Now for all $k\geq \max\{k_0,k_1\}$ we have
		\[
		\begin{array}{cl}
			\rho \left(f(x_k),f(x_{k+p})\right) \leq & 
			\rho \left(f(x_k), f_{n_k}(x_k)\right)+  \rho \left(f_{n_k}(x_k),f_{n_k}(x_{k+p})\right) \\ \\ & +\rho \left(f_{n_k}(x_{k+p}), f(x_{k+p})\right)\\ \\
			&	<\varepsilon.
		\end{array}
		\]
		That is, $f$ is Cauchy continuous on $X$.
	\end{proof}
	\begin{corollary}
		Let $(f_n)\in \mathfrak{sf}$ and $f\in Y^X$ be given. If $(f_n)\in \mathfrak{e}^{sc} _\mathfrak{sf}$ and $f_n\rightrightarrows f$, then $f_n\to_{c\alpha}f$.
	\end{corollary}
	\begin{proof}
		One can easily obtain it by using Proposition \ref{prop8} and Lemma \ref{alpha} (v).
	\end{proof}
	\begin{proposition}\label{totallyb}
		Let $X$ be a totally bounded set. Then $\mathfrak{e}^{sc}_\mathfrak{sf}= \mathfrak{e}^{su}_\mathfrak{sf}$.
	\end{proposition}
	\begin{proof}
		$\mathfrak{e}^{su}_\mathfrak{sf}\subset \mathfrak{e}^{sc}_\mathfrak{sf}$ is obvious from Definition \ref{defsexh} and Definition \ref{semicex}. Let $(f_n)\in \mathfrak{e}^{sc}_\mathfrak{sf}$ be given. Then, there exists sequence of increasing positive integers $(n_k)\subset \mathbb{N}$ such that $(f_{n_k})$ is Cauchy exhaustive. From Lemma \ref{lemmy} (iii), $(f_{n_k})\in \mathfrak{e}^u _\mathfrak{sf}$. So that, $(f_n)\in \mathfrak{e}^{su}_\mathfrak{sf}$.
	\end{proof}

	To provide a clear overview and make it easier to compare all the exhaustiveness notions discussed throughout this paper, we have collected their hierarchical relationships in Figure 2.
	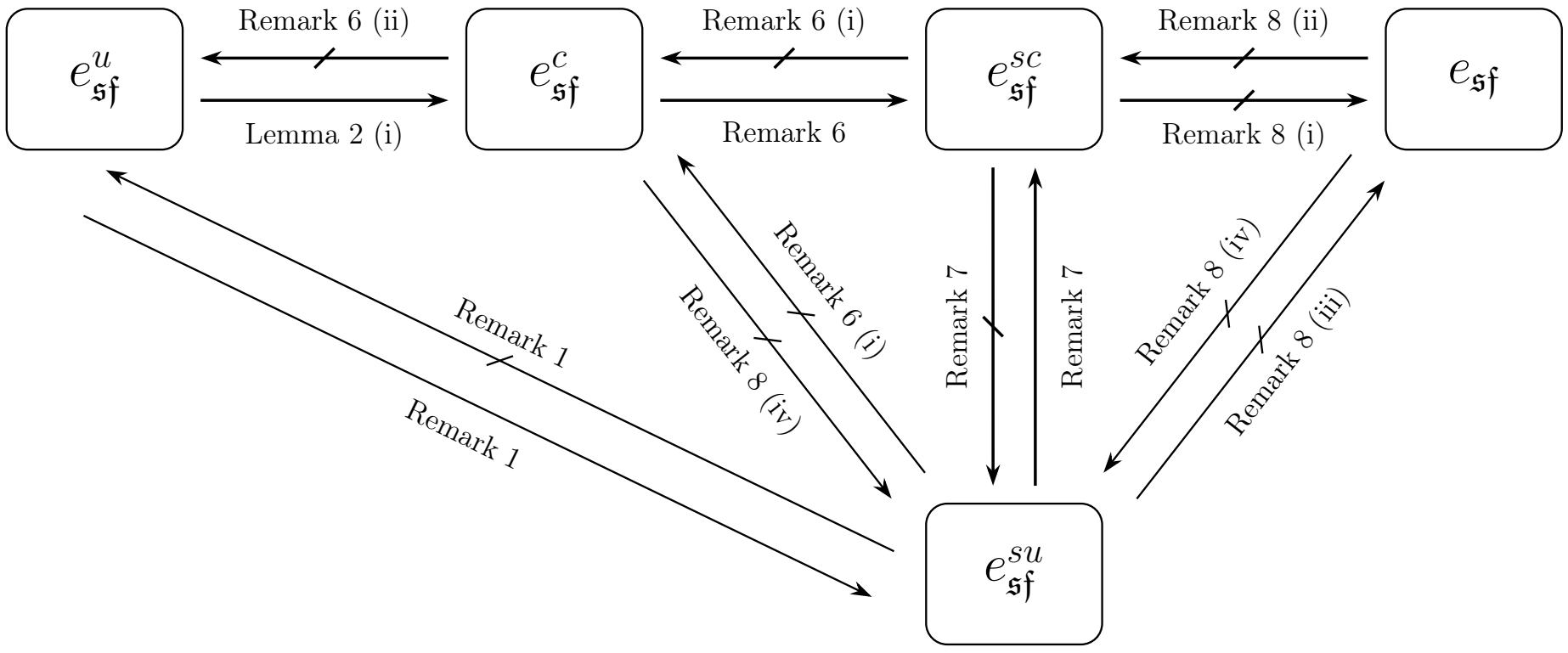
\begin{figure}[htbp]
		\centering
		\resizebox{1\textwidth}{!}{%
			\begin{tikzpicture}[
				scale=0.6, 
				>={Stealth[length=3mm, width=2mm]},
				node distance=4cm and 4cm, 
				mynode/.style={
					draw, thick, rounded corners=3mm,
					minimum width=2.5cm, minimum height=2.0cm,
					align=center, font=\huge 
				},
				obliqueCross/.style={
					decoration={
						markings,
						mark=at position 0.5 with {
							\draw[-] (-4pt,-4pt) -- (4pt,4pt);
						}
					},
					postaction={decorate}
				},
				lbl/.style={
					font=\large,
					inner sep=8pt
				}
				]
				
				\node[mynode] (N1) {$e_{\mathfrak{sf}}^u$};
				\node[mynode, right=of N1] (N2) {$e_{\mathfrak{sf}}^c$};
				\node[mynode, right=of N2] (N3) {$e_{\mathfrak{sf}}^{sc}$};
				\node[mynode, right=of N3] (N4) {$e_{\mathfrak{sf}}$};
				\node[mynode, below=5cm of N3] (N5) {$e_{\mathfrak{sf}}^{su}$};
				
				\def\offset{4mm} 
				\def\paroffset{5mm} 
				
				\draw[<-, very thick, obliqueCross] ($(N1.east) + (\offset, \paroffset)$) -- ($(N2.west) + (-\offset, \paroffset)$) 
				node[midway, above, lbl] {Remark 6 (ii)}; 
				\draw[->, very thick] ($(N1.east) + (\offset, -\paroffset)$) -- ($(N2.west) + (-\offset, -\paroffset)$) 
				node[midway, below, lbl] {Lemma 2 (i)};
				
				\draw[<-, very thick, obliqueCross] ($(N2.east) + (\offset, \paroffset)$) -- ($(N3.west) + (-\offset, \paroffset)$) 
				node[midway, above, lbl] {Remark 6 (i)}; 
				\draw[->, very thick] ($(N2.east) + (\offset, -\paroffset)$) -- ($(N3.west) + (-\offset, -\paroffset)$) 
				node[midway, below, lbl] {Remark 6};
				
				\draw[<-, very thick, obliqueCross] ($(N3.east) + (\offset, \paroffset)$) -- ($(N4.west) + (-\offset, \paroffset)$) 
				node[midway, above, lbl] {Remark 8 (ii)}; 
				\draw[->, very thick, obliqueCross] ($(N3.east) + (\offset, -\paroffset)$) -- ($(N4.west) + (-\offset, -\paroffset)$) 
				node[midway, below, lbl] {Remark 8 (i)};
				
				\draw[->, very thick, obliqueCross] ($(N3.south) + (-\paroffset, -\offset)$) -- ($(N5.north) + (-\paroffset, \offset)$) 
				node[midway, left=2pt, lbl] {\rotatebox{90}{Remark 7}};
				\draw[<-, very thick] ($(N3.south) + (\paroffset, -\offset)$) -- ($(N5.north) + (\paroffset, \offset)$) 
				node[midway, right=2pt, lbl] {\rotatebox{90}{Remark 7}};
				
				\coordinate (N2se_ext) at ($(N2.south east) + (4mm, -4mm)$);
				\coordinate (N5nw_ext) at ($(N5.north west) + (-4mm, 4mm)$);
				\draw[<-, thick, obliqueCross] ($(N2se_ext)!5mm!90:(N5nw_ext)$) -- ($(N5nw_ext)!5mm!-90:(N2se_ext)$) 
				node[midway, sloped, above, lbl] {Remark 6 (i)};
				\draw[->, thick, obliqueCross] ($(N2se_ext)!5mm!-90:(N5nw_ext)$) -- ($(N5nw_ext)!5mm!90:(N2se_ext)$) 
				node[midway, sloped, below, lbl] {Remark 8 (iv)};
				
				\coordinate (N4sw_ext) at ($(N4.south west) + (-4mm, -4mm)$);
				\coordinate (N5ne_ext) at ($(N5.north east) + (4mm, 4mm)$);
				\draw[<-, thick, obliqueCross] ($(N4sw_ext)!5mm!90:(N5ne_ext)$) -- ($(N5ne_ext)!5mm!-90:(N4sw_ext)$) 
				node[midway, sloped, below, lbl] {Remark 8 (iii)};
				\draw[->, thick, obliqueCross] ($(N4sw_ext)!5mm!-90:(N5ne_ext)$) -- ($(N5ne_ext)!5mm!90:(N4sw_ext)$) 
				node[midway, sloped, above, lbl] {Remark 8 (iv)};
				
				\coordinate (N1s_ext) at ($(N1.south) + (0mm, -10mm)$);
				\coordinate (N5w_ext) at ($(N5.west) + (-10mm, 0mm)$);
				\draw[<-, thick, obliqueCross] ($(N1s_ext)!6mm!90:(N5w_ext)$) -- ($(N5w_ext)!6mm!-90:(N1s_ext)$) 
				node[midway, sloped, above, lbl] {Remark 1};
				\draw[->, thick] ($(N1s_ext)!6mm!-90:(N5w_ext)$) -- ($(N5w_ext)!6mm!90:(N1s_ext)$) 
				node[midway, sloped, below, lbl] {Remark 1};
				
		\end{tikzpicture}}
		\caption{Relations between some types of exhaustiveness}
	\end{figure}
	
	\section{Applications on Approximation Theory}
	We will be concerned with positive and linear operators defined on $C_b (X)$. Let \( e_k(t) = t^k \), where \( k \in \mathbb{N}_0 := \mathbb{N} \cup \{0\} \) and \( t \in \mathbb{R} \). For \( X = [a, b] \), we present the Korovkin's Theorem to discuss an approximation property of positive and linear operator sequences on \( C_b(X) \):
	
	\begin{theorem} {\cite{korov}} {\label{korv}}
		Let $X = [a, b]$ and $ (L_n) $ be a sequence of positive linear operators on $C(X)$. If  $L_n(e_k)\rightrightarrows e_k$ for $k=0,1,2$ then $L_n(f)\rightrightarrows f$  for all $f\in C(X)$.
	\end{theorem}  
	
	We now state the Korovkin-type approximation theorems with respect to densely semi uniform exhaustiveness and densely semi Cauchy exhaustiveness. In \cite{erdem2},  it was claimed that the single test function $e_0$ is sufficient to guarantee approximation under uniform exhaustiveness. However, in what follows, we formally correct this assertion and  provide counterexamples. These counterexamples explicitly demonstrate that neither a single test function nor the three classical test functions are sufficient to guarantee the approximation. After we give their corrected proofs via restated theorems, consequently, we establish generalized Korovkin-type theorems under densely semi exhaustiveness and densely Cauchy exhaustiveness, thereby extending the theory to accommodate a  broader class of operator sequences.
	
	First, we provide a concise counterexample to demonstrate that the uniform exhaustiveness of the single test function $e_0$ is insufficient to guarantee the exhaustiveness for all continuous functions.
	
	\begin{example}
		Let $X=[0,1]$ and consider the sequence of positive linear operators defined by
		\[
		L_n(f;x) = f\left(\sin^2\left(n \frac{\pi}{2} x\right)\right)
		\]
		for $f\in C[0,1]$ and $x\in [0,1]$. For $e_0(x)=1$, we clearly have $L_n(e_0;x) = 1$. Thus, $(L_n(e_0))$ is uniformly exhaustive and bounded on $X$. 
		
		Consider $f(t)=t$, then we have $L_n(e_1;x) = \sin^2\left(n \frac{\pi}{2} x\right)$. The sequence $(L_n(e_1))$ fails to be uniformly exhaustive. Indeed, for the sequences $x_n = \frac{1}{n}$ and $y_n = 0$ with $|x_n - y_n| = \frac{1}{n} \to 0$, we have
		
		\[
		\begin{array}{cl}
			|L_n(e_1;x_n) - L_n(e_1;y_n)| &= \left| \sin^2\left(n \frac{\pi}{2} \frac{1}{n}\right) - \sin^2(0) \right|  \\ \\
			& = \sin^2\left(\frac{\pi}{2}\right) \not\to 0.
		\end{array}
		\]
		That is, $(L_n(e_1))$ fails to be uniformly exhaustive.
	\end{example}
	One might naturally assume that extending the exhaustiveness to all three classical test functions would resolve this issue. However, the following counterexample illustrates without requiring them to converge is still not enough to control the approximation for an arbitrary continuous function.

	\begin{example}\label{counter_3func}
		Let $X=[0,1]$ and consider the sequence of positive linear operators defined by
		\begin{align*}
			L_n(f;x) &= \left(1 - \sin^2(n \pi x)\right) \left[ \frac{1}{6}f(0) + \frac{2}{3}f\left(\frac{1}{2}\right) + \frac{1}{6}f(1) \right] \\
			&\quad + \sin^2(n \pi x) \left[ \frac{3}{4}f\left(\frac{1}{3}\right) + \frac{1}{4}f(1) \right]
		\end{align*}
		for $f \in C[0,1]$ and $x \in [0,1]$. Then, we have
		\[
		L_n(e_0;x) =  1,\quad 
		L_n(e_1;x) = \frac{1}{2} \quad \text{and} \quad
		L_n(e_2;x) = \frac{1}{3}.
		\]
		Thus,  $(L_n(e_0))$, $(L_n(e_1))$, and $(L_n(e_2))$ are uniformly exhaustive and bounded on $X$. However, for $e_3(t)=t^3$, we observe,
		\begin{align*}
			L_n(e_3;x) & = \frac{1}{4} + \frac{1}{36}\sin^2(n \pi x).
		\end{align*}
		Now, for given sequences $x_n = \frac{1}{2n}$ and $y_n = 0$ with $|x_n - y_n| \to 0$,  we have
		\[
		\begin{array}{cl}
			\displaystyle |L_n(e_3;x_n) - L_n(e_3;y_n)| &= \left| \left( \frac{1}{4} + \frac{1}{36}\sin^2\left(n \pi \frac{1}{2n}\right) \right) - \left( \frac{1}{4} + \displaystyle \frac{1}{36}\sin^2(0) \right) \right| \\ \\ 
			&= \frac{1}{36}\sin^2\left(\frac{\pi}{2}\right) \not\to 0.
		\end{array}
		\]
		That is, the sequence $(L_n(e_3))$ fails to be uniformly exhaustive.
	\end{example}
	
	We now present a corrected version of Theorem 3.4 from \cite{erdem5} and give its proof.
	
	\begin{theorem}\label{thm3.4}
		Let $X \subset \mathbb{R}$ be a compact subset and $x_0 \in X$. Let $(L_n)$ be a sequence of positive linear operators on $C(X)$. If $(L_n(e_i))$ is exhaustive at $x_0$ and converges pointwise to $e_i$ at $x_0$ for $i=0,1,2$, then $(L_n(f))$ is exhaustive at $x_0$ for all $f \in C(X)$.
	\end{theorem}
	
	\begin{proof}
		Let $f \in C(X)$, $x_0 \in X$ and $\varepsilon > 0$ be given. By the continuity of $f$ at $x_0$, there exists $\delta_1 > 0$ such that for all $t \in X$ that satisfies $|t - x_0| < \delta_1$, we get
		\[
		|f(t) - f(x_0)| < \frac{\varepsilon}{12} := A_1(\varepsilon).
		\]
		Since $f \in C(X)$, there exists $M > 0$ such that $|f(t)| \leq M$. Then, for all $t \in X$, we get
		\[
		|f(t) - f(x_0)| \leq A_1(\varepsilon) + \frac{2M}{\delta_1^2}(t - x_0)^2.
		\]
		By the linearity and monotonicity properties of positive linear operators, we have
		\[
		L_n(|f - f(x_0)|; x) \leq A_1(\varepsilon)L_n(e_0; x) + \frac{2M}{\delta_1^2}L_n((t - x_0)^2; x).
		\]
		By exhaustiveness and pointwise convergence of $(L_n(e_i))$ at $x_0$, there exists $\delta_0 > 0$ and $N_0 \in \mathbb{N}$ such that for all $x \in X$ and for all $n \geq N_0$ that satisfying $|x - x_0| < \delta_0$, we have
		\[
		|L_n(e_0; x) - L_n(e_0; x_0)| < \frac{\varepsilon}{3(|f(x_0)| + 1)} := A_2(\varepsilon).
		\]
		Furthermore, these hypotheses guarantee that for such $n \geq N_0$ and $x \in B(x_0; \delta_0)$, we have
		\[
		L_n((t - x_0)^2; x) < \frac{\varepsilon \delta_1^2}{12M} := A_3(\varepsilon)
		\]
		Now, if we choose $\delta = \min \{\delta_0, \delta_1\}$ and $N = N_0$ then for all $n > N$ and $x \in B(x_0; \delta)$, we have
		\begin{align*}
			|L_n(f; x) - L_n(f; x_0)| &\leq |L_n(f; x) - L_n(f(x_0); x)| \\
			& \quad + |L_n(f(x_0); x) - L_n(f(x_0); x_0)| \\ 
			&\quad + |L_n(f(x_0); x_0) - L_n(f; x_0)|  \\ 
			&\leq L_n(|f - f(x_0)|; x)  \\
			&\quad + |f(x_0)||L_n(e_0; x) - L_n(e_0; x_0)| \\
			&\quad + L_n(|f - f(x_0)|; x_0) \\
			&\leq  A_1(\varepsilon)L_n(e_0; x) + \frac{2M}{\delta_1^2}L_n((t - x_0)^2; x)  \\
			&\quad  + |f(x_0)|A_2(\varepsilon) + A_1(\varepsilon)L_n(e_0; x_0)\\
			&\quad  + \frac{2M}{\delta_1^2}L_n((t - x_0)^2; x_0)  \\
			&< \left[ 2A_1(\varepsilon) + \frac{2M}{\delta_1^2}A_3(\varepsilon) \right] + |f(x_0)|A_2(\varepsilon) \\
			&\quad + \left[ 2A_1(\varepsilon) + \frac{2M}{\delta_1^2}A_3(\varepsilon) \right] \\
			&< \varepsilon.
		\end{align*}
		Hence $(L_n(f))$ is exhaustive at $x_0$.
	\end{proof}
	
	We now give a well-known lemma that will be used in the proof of the next theorem. We omit its proof since it is straightforward; see \cite{rudin}.
	\begin{lemma}\label{lem4}
		Let $X$ be a compact metric space and $(f_n)$ be a sequence of functions on $X$. If $(f_n)$ is equicontinuous on $X$ and converges pointwise to a function $f$ on $X$, then $(f_n)$ converges uniformly to $f$ on $X$.
	\end{lemma}
	
	We now present a corrected version of Theorem 3.12 from \cite{erdem2} and provide its proof. 
	\begin{theorem}\label{thm3.12}
		Let $X \subset \mathbb{R}$ be a compact subset and $(L_n)$ be a sequence of positive linear operators on $C(X)$. If $(L_n(e_i))$ is uniformly exhaustive and converges pointwise to $e_i$ on $X$ for $i=0,1,2$, then $(L_n(f))$ is uniformly exhaustive on $X$ for all $f \in C(X)$.
	\end{theorem}
	
	\begin{proof}
		Let $f \in C(X)$ and $\varepsilon > 0$ be given. From boundedness of $f$ let define $M_1 := \sup_{x \in X} |f(x)|$.
		
		By Lemma \ref{exequi}, the uniform exhaustiveness of $(L_n(e_i))$ implies that the sequence $(L_n(e_i))$ is equicontinuous on the compact set $X$ for each $i \in \{0, 1, 2\}$. Since $(L_n(e_i))$ is equicontinuous and converges pointwise to $e_i$ on $X$, we have $(L_n(e_i))$ converges uniformly to $e_i$ on $X$ by Lemma \ref{lem4}.
		
		By the uniform boundedness and uniform convergence of $(L_n(e_0))$ to $e_0$, there exists $M_2 > 0$ and $n_1 \in \mathbb{N}$ such that $L_n(e_0; x) \leq M_2$ for all $x \in X$ and $n \geq n_1$.
		
		By uniform continuity of $f$ on $X$ there exists $\delta_1 = \delta_1(\varepsilon) > 0$ such that for all $t, y \in X$ with $d(t, y) < \delta_1$ we have
		\[
		|f(t) - f(y)| < \frac{\varepsilon}{6(M_2 + 1)} := A_1(\varepsilon).
		\]
		
		By uniform exhaustiveness of $(L_n(e_0))$ on $X$, there exists $\delta_2 = \delta_2(\varepsilon) > 0$ and $n_2 \in \mathbb{N}$ such that for all $x, y \in X$ with $d(x, y) < \delta_2$ and for all $n \geq n_2$ we have
		\[
		|L_n(e_0; x) - L_n(e_0; y)| < \frac{\varepsilon}{6(M_1 + 1)} := A_2(\varepsilon).
		\]
		
		Thus, for all $t, y \in X$, we get
		\[
		|f(t) - f(y)| \leq A_1(\varepsilon) + \frac{2M_1}{\delta_1^2}\left[d(t, y)\right]^2.
		\]
		By the linearity and monotonicity properties of positive linear operators, we have
		\[
		L_n(|f - f(y)|; y) \leq A_1(\varepsilon)L_n(e_0; y) + \frac{2M_1}{\delta_1^2}L_n((t - y)^2; y)
		\]
		and
		\[
		L_n(|f - f(y)|; x) \leq A_1(\varepsilon)L_n(e_0; x) + \frac{2M_1}{\delta_1^2}L_n((t - y)^2; x).
		\]
		Then we have
		\[
		L_n((t - y)^2; x) \leq 2L_n((t - x)^2; x) + 2\left[d(x, y)\right]^2 L_n(e_0; x).
		\]
		
		Thus, there exists $n_3 \in \mathbb{N}$ such that for all $n \geq n_3$ and $x, y \in X$, we have
		\[
		L_n((t - x)^2; x) < \frac{\varepsilon \delta_1^2}{24M_1 + 1} := A_3(\varepsilon)
		\]
		and symmetrically $L_n((t - y)^2; y) < A_3(\varepsilon)$.
		
		Since $\varepsilon, M_1, M_2$, and $\delta_1$ are fixed, one can choose $\delta_3 = \frac{\delta_1}{2} \sqrt{\frac{\varepsilon}{6M_1 M_2}} > 0$ such that for all $x, y \in X$ with $d(x, y) < \delta_3$, we have
		\[
		\frac{4M_1 M_2}{\delta_1^2} \left[d(x, y)\right]^2 < \frac{\varepsilon}{6}.
		\]
		Now if we choose $\delta = \min\{\delta_1, \delta_2, \delta_3\}$ and $N = \max\{n_1, n_2, n_3\}$ then for all $x, y \in X$ with $d(x, y) < \delta$ and $n \geq N$ we have
		\begin{align*}
			|L_n(f; x) - L_n(f; y)| &\leq |L_n(f; x) - L_n(f(y); x)| \\
			& \quad + |L_n(f(y); x) - L_n(f(y); y)| \\
			&\quad + |L_n(f(y); y) - L_n(f; y)| \\
			&\leq L_n(|f - f(y)|; x) \\ 
			&\quad + |f(y)| \cdot |L_n(e_0; x) - L_n(e_0; y)| \\
			&\quad + L_n(|f(y) - f|; y) \\
			&\leq \left[ A_1(\varepsilon)L_n(e_0; x) + \frac{4M_1}{\delta_1^2}L_n((t - x)^2; x)  \right. \\
			&\quad + \left. \frac{4M_1}{\delta_1^2}\left[d(x, y)\right]^2 L_n(e_0; x)+ M_1 A_2(\varepsilon) \right]   \\
			&\quad + \left[ A_1(\varepsilon)L_n(e_0; y) + \frac{2M_1}{\delta_1^2}L_n((t - y)^2; y) \right] \\
			&< \varepsilon,
		\end{align*}
		that is $(L_n(f))$ is uniformly exhaustive.
	\end{proof}

	\begin{remark}
		Korovkin’s theorem is not true for the concept of semi uniform exhaustiveness. However, as we can see in the next theorem, it can be written for densely semi uniform exhaustiveness. 
	\end{remark}

	\begin{theorem}\label{densilysemiuniform}
		Let $X \subset \mathbb{R}$ be a compact subset and $(L_n)$ be a sequence of positive linear operators on $C(X)$. If the sequence $(L_n(e_i))$ is densely semi uniform exhaustive and converges pointwise to $e_i$ on $X$ for $i=0,1,2$, then $(L_n(f))$ is densely semi uniform exhaustive on $X$ for all $f \in C(X)$.
	\end{theorem}
	
	\begin{proof}
		By the hypothesis of Theorem \ref{densilysemiuniform}, the sequence $(L_n(e_i))$ is densely semi uniform exhaustive on $X$ for each $i=0,1,2$. From Definition \ref{denslysemi}, there exist strictly increasing sequences of positive integers $(n_k^{(i)})$ with densities $d(\{n_k^{(i)}\})= 1$, such that $(L_{n_k^{(i)}}(e_i))$  are uniformly exhaustive on $X$ for $i=0,1,2$.
		
		Consider the set $ \{n_k^{(0)}\} \cap \{n_k^{(1)}\} \cap \{n_k^{(2)}\}=K =\{n_1<n_2<\cdots\}$ with density $1$. Thus, we have $(L_{n_k}(e_i))$ are uniformly exhaustive on $X$ for all $i=0,1,2$ simultaneously. Furthermore, since the $(L_n(e_i))$ converge pointwise to $e_i$ on $X$, it implies that  $(L_{n_k}(e_i))$ also converge pointwise to $e_i$ on $X$.
		
		Now, applying Theorem \ref{thm3.12} yields $(L_{n_k}(f))$ is uniformly exhaustive on $X$ for all $f \in C(X)$. Since $d(\{n_k\}) = 1$, the desired result follows directly from Definition \ref{denslysemi}.
	\end{proof}
	
	\begin{theorem}\label{denselysemicauchy}
		Let $X \subset \mathbb{R}$ be a compact subset and $(L_n)$ be a sequence of positive linear operators on $C(X)$. If the sequence $(L_n(e_i))$ is densely semi Cauchy exhaustive and converges pointwise to $e_i$ on $X$ for $i=0,1,2$, then $(L_n(f))$ is densely semi Cauchy exhaustive on $X$ for all $f \in C(X)$.
	\end{theorem}
	
	\begin{proof}
		Since compactness implies totally boundedness and the notion of semi Cauchy exhaustiveness on totally bounded sets is equivalent to semi uniform exhaustiveness,
		the proof is easily obtained from Theorem \ref{densilysemiuniform} by considering the
		Proposition \ref{totallyb}.
	\end{proof}
	
	Now we provide the following example to demonstrate that the approximation holds in the densely semi uniform exhaustive sense, while it fails in both the classical sense and the uniform exhaustiveness sense.
	\begin{example}
		Let $X=[0,1]$ and consider the Bernstein polynomials $B_n$ on $C[0,1]$. Then define the positive and linear operators as follows: for all $f\in UC(X)$ and $x\in [0,1]$
		\[
		L_n(f;x)=(1+g_n(x))B_n(f;x)
		\]
		where for all $n\in \mathbb{N}$, $g_n:[0,1]\to \mathbb{R}$, 
		\[
		g_n(x)=\begin{cases}
			\sin(nx),& \text{if $n\in S$}\\
			0,& \text{if $n\notin S$}
		\end{cases}
		\]
		where $S = \{k^2 : k \in \mathbb{N}\}$.	From here we have, 
		\[
		L_n(e_0;x)=(1+g_n(x))e_0(x).
		\]
		
		For all $n \notin S$, we have $g_n = 0$, which yields $L_n(e_i; x) = B_n(e_i; x)$. Because the classical Bernstein sequence is uniformly exhaustive which implies  $(L_n(e_i))$ is densely semi uniform exhaustive. Applying Theorem \ref{densilysemiuniform}, we conclude that $(L_n(f))$ is densely semi uniform exhaustive on $X$ for all $f \in C([0,1])$.
		
		However, $(L_n(e_0))$ is not uniformly exhaustive on $X$. Indeed, for the indices $n \in S$, consider the sequences $x_n = \pi/(4n)$ and $y_n = 0$ in $[0,1]$. While $|x_n - y_n| \to 0$, we have 
		\[
		|L_n(e_0;x_n) - L_n(e_0;y_n)| = \sin\left(\frac{\pi}{4}\right) = \frac{\sqrt{2}}{2} \not\to 0.
		\]
		
		Thus, although this example is mainly theoretical to show the differences between convergence classes, it clearly shows that these concepts work when classical conditions fail, whereas the Korovkin-type theorem fails in both the classical and uniformly exhaustive senses.
	\end{example}
	
	Now we provide an example that the densely condition is necessary for Theorem \ref{densilysemiuniform}.
	
	\begin{example}
		Let $X=[0,1]$. We define the function sequence $g_n : [0,1] \to \mathbb{R}$,
		\[
		g_n(x) = \begin{cases} 
			\sin^2\left(n \pi \left(x - \frac{1}{2}\right)\right), & x \in \left[\frac{1}{2}, \frac{1}{2} + \frac{1}{n}\right] \\ 
			0, & \text{otherwise} 
		\end{cases}
		\]
		for $n \geq 2$. It is clear that $g_n(x) \to 0$ pointwise. Now, consider the sequence of positive linear operators defined as:
		\[
		L_n(f;x) = (1 - g_n(x)) B_n(f;x) + g_n(x) \mu_n(f)
		\]
		where $\mu_n(f)$ is given by:
		\[
		\mu_n(f) = \begin{cases} 
			f(1), & \text{if } n \equiv 0 \pmod 3 \\ \\
			\displaystyle \frac{1}{2}f(0) + \frac{1}{2}f(1), & \text{if } n \equiv 1 \pmod 3 \\ \\
			\displaystyle \frac{3}{4}f(0) + \frac{1}{4}f(1), & \text{if } n \equiv 2 \pmod 3
		\end{cases}
		\]
		Since $g_n(x) \to 0$ pointwise and $B_n(e_i;x) \to e_i(x)$ for $i=0,1,2$, we have $L_n(e_i;x) \to e_i(x)$. 
		
		For the specific subsequences $n=3k$, $n=3k+1$ and $n=3k+2$, the sequences $(L_{3k}(e_0))$,  $(L_{3k+1}(e_1))$ and $(L_{3k+2}(e_2))$ are uniformly exhaustive. Thus, $(L_n(e_i))$ is semi uniform exhaustive on $X$ for $i=0,1,2$.	
		
		However, the sequence $(L_n(e_3))$ lacks semi uniform exhaustiveness. Note that
		\[
		B_n\left(e_3; \frac{1}{2}\right) = \left(\frac{1}{2}\right)^3 + \frac{3\left(\frac{1}{2}\right)^2\left(1-\frac{1}{2}\right)}{n} = \frac{1}{8} + \frac{3}{8n}.
		\]
		Now, consider the sequences  $x_n = \frac{1}{2} + \frac{1}{2n}$ and $y_n = \frac{1}{2}$ with $|x_n - y_n| = \frac{1}{2n}\to 0$ . Notice that $g_n(x_n) = 1$ and $g_n(y_n) = 0$. It follows that:
		\[
		\begin{array}{cl}
			|L_n(e_3;x_n) - L_n(e_3;y_n)| &= \left| \mu_n(e_3) - B_n\left(e_3; \frac{1}{2}\right) \right| \\ \\ 
			& > \frac{1}{4} - \left( \frac{1}{8} + \frac{3}{8n} \right) \not\to \ 0.
		\end{array}
		\]
		The sequence $(L_n(e_3))$ contains absolutely no uniformly exhaustive subsequence. That is, $(L_n(e_3))$ fails to be semi uniform exhaustive.
	\end{example}
	
	\section{Conclusion and Future Work}
	In this paper, we introduced the concepts of semi Cauchy alpha convergence and semi Cauchy exhaustiveness for sequences of functions between metric spaces. We demonstrated that this mode of convergence and notion of exhaustiveness, although weaker than Cauchy alpha convergence, still guarantees the Cauchy continuity of the limit function. We also gave several relationships about semi Cauchy alpha convergence and semi Cauchy exhaustiveness with existing notions. Additionally, we gave Korovkin-type approximation theorems for densely semi uniform exhaustive and densely semi Cauchy exhaustive operator sequences, which generalizes the classical Korovkin theorem.
	
	For future work, the present study opens several promising research directions. One natural extension is to investigate the statistical and ideal versions of semi Cauchy alpha convergence and semi Cauchy exhaustiveness, and to examine their behavior within various sequence spaces. Furthermore, exploring these new notions in the context of broader approximation processes involving different positive linear operators could yield valuable results. Finally, a detailed comparison of these newly introduced concepts with existing notions, requires further theoretical proofs and specific counterexamples, which we also recommend for the future studies.
	
	\subsection*{Acknowledgment}
	The author thanks the anonymous referees for the many comments and suggestions to improve this article.
	\subsection*{Conflict of interest}
	The author declares that they have no conflict of interest.

	\end{document}